\documentclass[a4paper,11pt]{article}
\usepackage{hyperref}
\hypersetup{
    colorlinks=true,
    linktoc=all,
    linkcolor=red,
    citecolor=blue,
}
\usepackage{graphicx}
\usepackage{tikz}
\usepackage{pgfplots}
\pgfplotsset{compat=1.18}
\usepackage{amssymb}
\usepackage{latexsym, bm}
\usepackage{multicol}
\usepackage{indentfirst}
\usepackage{amsfonts}
\usepackage{amsmath}
\usepackage{setspace}

\usepackage{amsthm}

\newtheoremstyle{compact}
  {6pt plus 1pt minus 1pt}   
  {6pt plus 1pt minus 1pt}   
  {\itshape}                 
  {}                         
  {\bfseries}                
  {.}                        
  {.4em}                     
  {}                         

\theoremstyle{compact}

\newtheorem{theorem}{Theorem}[section]
\newtheorem{lemma}[theorem]{Lemma}

\newtheorem{corollary}[theorem]{Corollary}

\newcommand{\bk}{\operatorname{bk}}
\newcommand{\RR}{\mathcal R}
\newcommand{\BB}{\mathcal B}

\begin{document}
\title{Off-diagonal Ramsey numbers of generalized books\thanks{$^{1}$Center for Discrete Mathematics, Fuzhou University,
Fuzhou 350108, P.~R.~China. Email: {\tt 1415088965@qq.com, linqizhong@fzu.edu.cn}. $^{2}$School of Mathematical Sciences, University of Science and Technology of China, Hefei 230026, P.~R.~China. Email: {\tt 1807951575@qq.com}. Supported in part by National Key R\&D Program of China (Grant No. 2023YFA1010202) and NSFC (No.\ 12571361).}}
\date{}

\author{Lulu Dai$^{1}$ \quad Chunchao Fan$^{2}$ \quad Qizhong Lin$^{1}$}

\maketitle

\begin{abstract}
For a fixed integer \(r\ge 3\), let \(B_n^{(r)}\) be the graph consisting of \(n\) copies of the complete graph \(K_{r+1}\) sharing a common \(K_r\). The asymptotics of the off-diagonal Ramsey number \(R(B_{\lceil\alpha n\rceil}^{(r)},B_n^{(r)})\) were previously known only for sufficiently small \(\alpha\), due to Nikiforov and Rousseau, and for \(\alpha\) sufficiently close to \(1\), due to Conlon, Fox and Wigderson. We prove that for every \(0<\alpha\le 1\),
\[
R(B_{\lceil\alpha n\rceil}^{(r)},B_n^{(r)})
=
\left(\max\left\{r,(1+\alpha^{1/r})^r\right\}+o(1)\right)n.
\]
This answers the question of Conlon, Fox and Wigderson about the intermediate range for every \(r\ge3\). The transition from the complete \(r\)-partite construction to the biased random construction occurs at \(\alpha_r=(r^{1/r}-1)^r\). Our proof combines a refined regularity lemma with a new uniform scalar inequality governing the extension counts of monochromatic cliques.

\end{abstract}

\section{Introduction}
For graphs $F$ and $G$, let the Ramsey number $R(F,G)$ denote the least integer $N$ such that every red/blue edge colouring of $K_N$ contains a red copy of $F$ or a blue copy of $G$. The generalized book $B_n^{(r)}=K_r+\overline{K_n}$ consists of $n$ copies of $K_{r+1}$ sharing a common \(K_r\), called the \emph{spine}; the remaining vertices are its \emph{pages}.

A central open problem in Ramsey theory is to determine the asymptotic order of $R(K_n,K_n)$. Ramsey's original proof of the finiteness of these classical Ramsey numbers proceeds by establishing the finiteness of certain book Ramsey numbers \cite{Ramsey}. The Erd\H{o}s--Szekeres upper bound for $R(K_n,K_n)$ and its subsequent improvements by Conlon and Sah can likewise be phrased in terms of books \cite{ES,Conlon2009,Sah2023}. More recently, Campos, Griffiths, Morris and Sahasrabudhe proved $R(K_n,K_n)\le(4-\varepsilon)^n$ for some $\varepsilon>0$ using a \emph{book algorithm} \cite{CGMS}.

For diagonal book Ramsey numbers, Erd\H{o}s, Faudree, Rousseau and Schelp \cite{ERS}, and independently Thomason \cite{Thomason}, established bounds of the form
\[
(2^r-o(1))n\le R(B_n^{(r)},B_n^{(r)})\le 4^r n.
\]
Writing $B_n=B_n^{(2)}$, Rousseau and Sheehan~\cite{RS} proved that \(R(B_n,B_n)\le 4n+2\) for every \(n\), with equality whenever \(4n+1\) is a prime power. Thus $R(B_n,B_n)=(4+o(1))n.$
Generally, Conlon \cite{Conlon} established for every fixed integer $r$, 
\[R(B_n^{(r)},B_n^{(r)})=(2^r+o(1))n.\]
Conlon, Fox and Wigderson \cite{CFW22} later gave an alternative proof with a better error term that avoids the full regularity lemma.

We now turn to the general case of $R(B_m^{(r)},B_n^{(r)})$ for $1\le m\le n$. The Chv\'atal--Harary bound \cite{CH} gives that for all positive integers $r,m,n$,
\begin{equation}\label{eq:partite-lower}
 R(B_m^{(r)},B_n^{(r)})\ge r(n+r-1)+1.
\end{equation}
To see this, partition $r(n+r-1)$ vertices into $r$ equal parts and colour edges within parts blue and edges between parts red. The study of graphs for which the Chv\'atal--Harary bound is attained is known as \emph{Ramsey goodness}; it was systematically developed by Burr and Erd\H{o}s \cite{BE} (see also the survey \cite{CFS}). For books, Nikiforov and Rousseau \cite{NR} proved that this bound is attained when $m/n$ is sufficiently small: for every fixed $r\ge2$, there is $c_0(r)>0$ such that, for each fixed $0<\alpha\le c_0(r)$ and all sufficiently large \(n\),
\[
R(B_{\lceil\alpha n\rceil}^{(r)},B_n^{(r)}) = r(n+r-1)+1.
\]
Fox, He and Wigderson \cite{FHW} later improved the quantitative bounds using a proof that avoids the regularity lemma.

A second lower bound is given by considering a biased random colouring. For fixed \(0<\alpha\le1\), set
\[
 p=\frac{1}{1+\alpha^{1/r}},\qquad q=1-p,
\]
and colour each edge blue with probability \(p\) and red with probability \(q\), independently. A fixed blue \(K_r\) has about \(p^rN\) common blue neighbours, while a fixed red \(K_r\) has about \(q^rN\) common red neighbours. Taking \(N=(p^{-r}-o(1))n\) balances these expectations at \(n\) and \(\alpha n\), respectively, since \((q/p)^r=\alpha\). Chernoff's inequality and the union bound yield
\begin{equation}\label{eq:random-lower}
 R(B_{\lceil\alpha n\rceil}^{(r)},B_n^{(r)})
 \ge\bigl((1+\alpha^{1/r})^r-o(1)\bigr)n.
\end{equation}
Conlon, Fox and Wigderson \cite[Theorem~1.3]{CFW23} proved that this random lower bound is asymptotically sharp for \(\alpha\ge c_1(r)\), for some \(c_1(r)>0\). Moreover, one may take
\[
c_1(r)=\left((1+o(1))\frac{\log r}{r}\right)^r
\]
as \(r\to\infty\). However, their explicit estimate for \(c_1(r)\) is established only for sufficiently large \(r\), and their results provide limited information for fixed small values of \(r\). In particular, when \(r=2\), they were unable to establish \(c_1(2)<1\).

Conlon, Fox and Wigderson \cite{CFW23} also established thresholds \(c_0'(r)\le c_0(r)\) and \(c_1'(r)\ge c_1(r)\) such that for \(0<\alpha\le c_0'(r)\), every near-extremal colouring has essentially the same structure as the standard colouring whose red graph is a balanced complete \(r\)-partite graph, while for \(c_1'(r)\le\alpha\le1\), every near-extremal colouring is quasirandom with blue density \(p=(1+\alpha^{1/r})^{-1}\). 

Conlon, Fox and Wigderson~\cite[Section~6]{CFW23} asked what happens in the intermediate range. In particular, they raised the possibility that the two classical constructions might both be asymptotically optimal at the point where their lower bounds have the same leading coefficient.

For ordinary books, Nikiforov and Rousseau~\cite{NR05} proved that \(R(B_{\lceil\alpha n\rceil},B_n)=2n+3\) for fixed \(0<\alpha<1/6\) and all sufficiently large \(n\). Fan, Lin and Yan~\cite{FLY} showed that the random lower bound is asymptotically sharp for \(1/4\le\alpha\le1\), with the endpoint \(\alpha=1/4\) also obtained independently by Chen and Lin~\cite{CL}. 
In our earlier work~\cite{DFL2026}, we determined the asymptotic
formula for \(R(B_{\lceil\alpha n\rceil},B_n)\) throughout the
remaining interval \(1/6<\alpha<1/4\) by proving matching upper bounds.
This completed the asymptotic picture for ordinary books and identified
the exact threshold \(\alpha_0=(52-16\sqrt3)/121\) at which the biased
random construction becomes asymptotically optimal. For
\(1/6<\alpha<\alpha_0\), a third construction determines the leading
coefficient, which strictly exceeds those of both classical constructions.

In contrast, the situation simplifies for generalized books with larger spine sizes. Our main theorem demonstrates that for every fixed \(r\ge3\), no such intermediate regime exists: the two classical constructions alone determine the asymptotics across the entire parameter range \(0<\alpha\le1\).

\begin{theorem}\label{thm:main}
Fix an integer $r\ge3$. For every fixed $0<\alpha\le1$,
\[
 R(B_{\lceil\alpha n\rceil}^{(r)},B_n^{(r)})
 =\left(\max\{r,(1+\alpha^{1/r})^r\}+o(1)\right)n.
\]
\end{theorem}

Put $\alpha_r=(r^{1/r}-1)^r$, the value at which the leading coefficients in \eqref{eq:partite-lower} and \eqref{eq:random-lower} coincide. The complete $r$-partite construction is asymptotically optimal for $0<\alpha\le\alpha_r$, and the biased random construction is asymptotically optimal for $\alpha_r\le\alpha\le1$. 

For the upper bound in the random regime, consider \(r+1\) internally regular clusters. Suppose each cluster has red internal density at least \(1/3\) and every pair of clusters is regular with blue density bounded away from zero. Each cluster supplies a red \(K_r\) as a potential spine. Omitting any one cluster leaves \(r\) clusters across which we can choose a blue \(K_r\). A weighted sum of the resulting \(r+1\) red and \(r+1\) blue extension estimates gives the symmetric expression studied in Section~\ref{sec:scalar}. Our lower bound for this expression forces one of the desired books. Thus, in a colouring avoiding both books, the auxiliary graph on the red-majority clusters is \(K_{r+1}\)-free, and the same holds with the colours reversed. In Section~\ref{sec:ramsey}, Tur\'an's theorem gives the factor \(1/r\) in the resulting page estimates, and averaging the densities between the two classes of clusters completes the proof.

\section{One scalar principle for every \texorpdfstring{$r\ge3$}{r >= 3}}\label{sec:scalar}
For each integer $r\ge3$, let
\[
 I_r=[1-r^{-1/r},r^{-1/r}].
\]
For $s\in(0,1)$, write $q=1-s$, and define
\[
 \Psi_{r,s}(x_1,\ldots,x_{r+1})
 =\sum_{i=1}^{r+1}x_i^r+
 \left(\frac qs\right)^{r-1}\sum_{j=1}^{r+1}\prod_{i\ne j}(1-x_i).
\]
A single scalar statement, sharing the same symmetric equality configuration, drives the Ramsey argument for every spine size.
We first establish a symmetry criterion for interior minima, then exclude boundary cases via a one-variable inequality.

\begin{theorem}[Uniform scalar inequality]\label{thm:scalar}
For every integer $r\ge3$, every $s\in I_r$ and every
$x\in[0,1]^{r+1}$,
\begin{equation*}\label{eq:scalar}
 \Psi_{r,s}(x)\ge(r+1)(1-s)^{r-1}.
\end{equation*}
Equality holds precisely at $x_1=\cdots=x_{r+1}=1-s$.
\end{theorem}

\subsection{A Hessian criterion for symmetry}
For variables $u_1,\ldots,u_n$, let $e_d(u_1,\ldots,u_n)$ denote
the elementary symmetric polynomial of degree $d$:
\[
 e_d(u_1,\ldots,u_n)
 =\sum_{1\le i_1<\cdots<i_d\le n}
       u_{i_1}\cdots u_{i_d}.
\]
We use the convention that \(e_{d}(u_1, \dots, \widehat{u_i}, \dots, u_n)\) denotes the elementary symmetric polynomial of degree $d$ in the variables with \(u_i\) omitted. We also set $e_0=1$ and $e_j=0$ when $j<0$ or
$j$ exceeds the number of available variables.

\begin{lemma}[Interior symmetry criterion]\label{lem:hessian-symmetry}
Let $r\ge3$, $n\ge d\ge2$ and $C>0$. Define
\[
 F(u_1,\ldots,u_n)
 =\sum_{i=1}^n(1-u_i)^r+C e_d(u_1,\ldots,u_n).
\]
Every local minimum of $F$ in $(0,1)^n$ satisfies
\(
 u_1=\cdots=u_n.
\)
\end{lemma}
\begin{proof}
Suppose for contradiction that an interior local minimum has two unequal coordinates. By
symmetry, write them as $u_1=a$ and $u_2=b$, where $0<a<b<1$,
and denote the remaining $n-2$ coordinates by $R$.

At an interior local minimum, every first partial derivative of $F$
vanishes. Since
\[
 \frac{\partial F}{\partial u_i}
 =-r(1-u_i)^{r-1}
   +C\frac{\partial e_d}{\partial u_i},
 \qquad
 \frac{\partial e_d}{\partial u_i}
 =e_{d-1}(u_1,\ldots,\widehat{u_i},\ldots,u_n),
\]
applying the stationarity conditions to $u_1=a$ and $u_2=b$, and
expanding the elementary symmetric polynomials, gives
\[
 \begin{aligned}
 r(1-a)^{r-1}
   &=C e_{d-1}(b,R)=C(e_{d-1}(R)+b e_{d-2}(R)),\\
 r(1-b)^{r-1}
   &=C e_{d-1}(a,R)=C(e_{d-1}(R)+a e_{d-2}(R)).
 \end{aligned}
\]

Subtracting the second equation from the first and dividing by
$b-a>0$ gives
\begin{equation}\label{eq:hessian-cross}
 C e_{d-2}(R)
 =r\frac{(1-a)^{r-1}-(1-b)^{r-1}}{b-a}.
\end{equation}

Put $g(t)=(1-t)^{r-2}$ and
\[
 \overline g=\frac1{b-a}\int_a^b g(t)\,dt.
\]
By the fundamental theorem of calculus,
\[
 (1-a)^{r-1}-(1-b)^{r-1}
 =(r-1)\int_a^b(1-t)^{r-2}\,dt.
\]
Thus \eqref{eq:hessian-cross} becomes
\[
 C e_{d-2}(R)=r(r-1)\overline g.
\]

We now compute the Hessian entries involving $u_1$ and $u_2$. Since $e_d$ is linear in each variable separately, we have
\[
\frac{\partial^2 e_d}{\partial u_i^2}=0
\quad (i=1,2),
\qquad
\frac{\partial^2 e_d}{\partial u_1\partial u_2}
=e_{d-2}(R).
\]
It follows that
\[
 \begin{aligned}
 F_{11}
 &=r(r-1)(1-a)^{r-2}
   =r(r-1)g(a),\\
 F_{22}
 &=r(r-1)(1-b)^{r-2}
   =r(r-1)g(b),\\
 F_{12}
 &=C e_{d-2}(R)
   =r(r-1)\overline g.
 \end{aligned}
\]

We next prove that
\begin{equation}\label{eq:logconcave-average}
 \overline g>\sqrt{g(a)g(b)}.
\end{equation}
Since
\[
 \log g(t)=(r-2)\log(1-t),
 \qquad
 (\log g)''(t)=-\frac{r-2}{(1-t)^2}<0,
\]
the function $\log g$ is strictly concave. Therefore, for $0<\lambda<1$, $\log g((1-\lambda)a+\lambda b) >(1-\lambda)\log g(a)+\lambda\log g(b)$, and then $g((1-\lambda)a+\lambda b) >g(a)^{1-\lambda}g(b)^\lambda.$
Integrating and using $t=(1-\lambda)a+\lambda b$, we obtain
\[
\begin{aligned}
 \overline g
 &=\frac1{b-a}\int_a^b g(t)\,dt
  =\int_0^1g((1-\lambda)a+\lambda b)\,d\lambda\\
 &>\int_0^1g(a)^{1-\lambda}g(b)^\lambda\,d\lambda
  =\int_0^1\exp\bigl((1-\lambda)\log g(a)+\lambda\log g(b)\bigr)
    \,d\lambda\\
 &\ge
  \exp\left(\int_0^1\bigl((1-\lambda)\log g(a)+\lambda\log g(b)\bigr)
  \,d\lambda\right)\\
 &=\exp\left(\frac{\log g(a)+\log g(b)}2\right)
  =\sqrt{g(a)g(b)},
\end{aligned}
\]
where the last inequality follows from Jensen's inequality.
This proves \eqref{eq:logconcave-average}.

The corresponding $2\times2$ principal minor of the Hessian is
\[
 \begin{aligned}
 F_{11}F_{22}-F_{12}^2
 &=r^2(r-1)^2\bigl(g(a)g(b)-\overline g^{\,2}\bigr) < 0.
 \end{aligned}
\]
This is impossible at a local minimum, where the Hessian must be
positive semidefinite. Hence no two coordinates can be unequal.
\end{proof}

\subsection{An elementary root inequality}
\begin{lemma}\label{lem:root}
For every integer $r\ge3$,
\begin{equation}\label{eq:root}
 r^{1/r}+r^{-1/(r-1)}>2.
\end{equation}
\end{lemma}
\begin{proof}
For $r=3$, we have \[3^{1/3}+3^{-1/2} > \frac{10}{7} + \frac{4}{7} = 2.\]
Now suppose \(r\ge4\), and put \(a=\frac{\log r}{r}\) and \(b=\frac{\log r}{r-1}\). We have \(0<a<b<1\).
Taylor's theorem gives
\[
 e^a>1+a+\frac{a^2}{2},\qquad
 e^{-b}>1-b+\frac{b^2}{2}-\frac{b^3}{6}
       >1-b+\frac{b^2}{3}.
\]
The Taylor remainders in the first two bounds are positive because
the third derivative of \(e^x\) and the fourth derivative of \(e^{-x}\)
are positive. The last inequality uses \(b<1\). Therefore
\[
 \begin{aligned}
 e^a+e^{-b}
 &>2+a-b+\frac{a^2}{2}+\frac{b^2}{3}\\
 &=2+\frac{\log r}{6r^2(r-1)^2}
   \bigl((5r^2-6r+3)\log r-6r(r-1)\bigr).
 \end{aligned}
\]
It remains to show that the bracket is positive. Since
\(5r^2-6r+3>0\), this is equivalent to
\[
 \log r>\frac{6r(r-1)}{5r^2-6r+3}.
\]
Now observe that
\[
 \frac54-\frac{6r(r-1)}{5r^2-6r+3}
 =\frac{(r-3)^2+6}{4(5r^2-6r+3)}>0,
\]
so the right-hand side is less than \(5/4\). On the other hand,
since \(r\ge4\),
\[
 \log r\ge\log4>\frac54.
\]
Thus the bracket is positive, proving \eqref{eq:root}.
\end{proof}

\subsection{Proof of the scalar inequality}
\begin{proof}[Proof of Theorem~\ref{thm:scalar}]
Put $u_i=1-x_i$ and $C=(q/s)^{r-1}$. Since there are $r+1$
coordinates, the sum of products in the definition of $\Psi_{r,s}$
is exactly the elementary symmetric polynomial $e_r(u_1,\ldots,u_{r+1})$.
Thus it is enough to prove
\begin{equation}\label{eq:scalar-u}
 F(u_1,\ldots,u_{r+1})
 :=\sum_{i=1}^{r+1}(1-u_i)^r+C e_r(u_1,\ldots,u_{r+1})
 \ge T,
 \qquad T=(r+1)q^{r-1}.
\end{equation}
At the diagonal point $u_1=\cdots=u_{r+1}=s$, equality holds:
\[
 F(s,\ldots,s)
 =(r+1)\bigl(q^r+C s^r\bigr)
 =(r+1)q^{r-1}=T.
\]
We show that it is the unique global minimizer.

First note that $q\le r^{-1/r}$, because $s\in I_r$. Hence
\[
 T\le(r+1)r^{-(r-1)/r}=\phi(r).
\]
For $t\ge3$, the function
$
 \phi(t)=(t+1)t^{-(t-1)/t}
$
is strictly decreasing, since
\[
 \frac{d}{dt}\log\phi(t)
 =\frac{1-(t+1)\log t}{t^2(t+1)}<0,
\]
where $\log t>1$ for $t\ge3$. Moreover,
$
 \phi(3)=\frac{4}{3^{2/3}}\approx1.923<2.
$
Thus $\phi(r)\le\phi(3)<2$, and consequently $T<2$.

The function $F$ is continuous on the compact cube $[0,1]^{r+1}$,
so it attains a global minimum. At the diagonal point
$(s,\ldots,s)$, we have $F(s,\ldots,s)=T<2$. Hence the global
minimum is strictly less than $2$.

Now suppose that a global minimizer has at least two zero
coordinates. Without loss of generality, let $u_1=u_2=0$.
Then $(1-u_1)^r=(1-u_2)^r=1$. Since all coordinates lie in
$[0,1]$ and $C>0$, all remaining terms in $F$ are nonnegative.
Thus $F\ge2$, a contradiction. Therefore, no global minimizer
can have two or more zero coordinates.

We next show that no coordinate of a global minimizer can equal $1$. Indeed, if $u_1=1$, then
\[
 \frac{\partial F}{\partial u_1}
 =C e_{r-1}(u_2,\ldots,u_{r+1}).
\]
If at most one of the other coordinates is zero, then $e_{r-1}(u_2,\ldots,u_{r+1})>0$, so $\partial F/\partial u_1>0$ at $u_1=1$. Consequently, decreasing $u_1$ slightly decreases $F$, contradicting global minimality. If at least two of the other coordinates are zero, the point has at least two zero coordinates, which has already been ruled out. Thus no coordinate of a global minimizer can equal $1$.

It remains to exclude a point with exactly one zero coordinate.
Suppose $u_1=0$. All other coordinates must then lie in $(0,1)$.
On this face, the restriction of $F$ is
\[
 1+\sum_{i=2}^{r+1}(1-u_i)^r
   +C\prod_{i=2}^{r+1}u_i.
\]
A global minimizer of $F$ would be a local minimum of this restricted
function. Lemma~\ref{lem:hessian-symmetry}, applied with $n=d=r$,
therefore forces
\[
 u_2=\cdots=u_{r+1}=v
\]
for some $v\in(0,1)$. Differentiating along this face gives
\[
 -r(1-v)^{r-1}+Cv^{r-1}=0.
\]
Let $A=r^{1/(r-1)}$. Solving the last equation yields
\begin{equation*}\label{eq:face-v}
 v=\frac{As}{q+As}.
\end{equation*}
We now move from this boundary point into the cube by increasing
$u_1$. The inward derivative is
\[
 \left.\frac{\partial F}{\partial u_1}\right|_{(0,v,\ldots,v)}
 = -r+C e_{r-1}(v,\ldots,v)
 =r(Cv^{r-1}-1)
 =r\left[\left(\frac{Aq}{q+As}\right)^{r-1}-1\right].
\]
By Lemma~\ref{lem:root} and $A=r^{1/(r-1)}$,
\[
 r^{1/r}+r^{-1/(r-1)}>2
 \iff r^{1/r}>2-A^{-1}
 \iff 1-r^{-1/r}>\frac{A-1}{2A-1}.
\]
Since $s\ge1-r^{-1/r}$, it follows that
$ s>\frac{A-1}{2A-1}.$
Using $q=1-s$, we obtain
\[
 s>\frac{A-1}{2A-1}
 \iff (2A-1)s>A-1
 \iff A(1-s)<1-s+As
 \iff Aq<q+As.
\]
Thus the inward derivative is strictly negative. Increasing $u_1$
slightly therefore decreases $F$, contradicting the assumed
minimality of the boundary point.

Every global minimizer is consequently in the open cube
$(0,1)^{r+1}$. Lemma~\ref{lem:hessian-symmetry}, now applied with
$n=r+1$ and $d=r$, shows that all its coordinates are equal,
say $u_1=\cdots=u_{r+1}=u$. The stationarity equation is
\[
 -(1-u)^{r-1}+Cu^{r-1}=0,
\]
so $1-u=(q/s)u$ and hence $u=s$. Its value is $T$.
This proves \eqref{eq:scalar-u}. Moreover, any equality point
would itself be a global minimizer, so the equality condition is
exactly $u_1=\cdots=u_{r+1}=s$, or equivalently
$x_1=\cdots=x_{r+1}=1-s$.
\end{proof}

\section{A uniform Ramsey transfer for \texorpdfstring{$r\ge3$}{r >= 3}}\label{sec:ramsey}
\subsection{Tools}\label{lower}
Fix any integer $r\ge3$. For vertex sets $U,W$ in a graph $G$, not necessarily disjoint, define $d_G(U,W)=e_G(U,W)/(|U||W|)$, with edges counted as ordered adjacent pairs in $U\times W$. For a vertex $v\in G$, let $d_G(v,U)=|N(v)\cap U|/|U|$. For $\varepsilon>0$, a pair $(U,W)$ is \emph{$\varepsilon$-regular} if $|d_G(U',W')-d_G(U,W)|\le\varepsilon$ whenever $U'\subseteq U$ and $W'\subseteq W$ satisfy $|U'|\ge\varepsilon|U|$ and $|W'|\ge\varepsilon|W|$; a set $U$ is internally regular if $(U,U)$ is regular.
A partition is \emph{equitable} if its part sizes differ by at most one.

Szemer\'edi's regularity lemma~\cite{sze78} gives an equitable
partition into a bounded number of parts in which all but a small
fraction of the pairs of distinct parts are regular. We use the
following refinement of Conlon, Fox and Wigderson, in which every
part is internally regular and forms an irregular pair with only
a small fraction of the other parts.

\begin{lemma}[Conlon, Fox and Wigderson {\cite[Lemma~2.1]{CFW22}}]
\label{lem:regularity}
For every $\eta>0$ and every positive integer $M_0$, there is an
integer $M=M(\eta,M_0)$ such that every sufficiently large graph
has an equitable partition into $k$ parts $V_1,\ldots,V_k$, where
$M_0\le k\le M$. Each $V_i$ is internally $\eta$-regular, and for
each $i$ there are at most $\eta k$ indices $j\ne i$ for which
$(V_i,V_j)$ is not $\eta$-regular.
\end{lemma}

To count the pages of a book, we use the following estimate for the
probability that a given vertex extends a random \(K_r\) to a \(K_{r+1}\).
\begin{lemma}[Clique-extension estimate \cite{CFW22}]\label{lem:extension-prob}
Let $U_1,\ldots,U_r$ be possibly repeated vertex sets in a graph $G$.
Suppose every pair $(U_i,U_j)$, $i<j$, is $\eta$-regular and
\[
 \prod_{i<j}d_G(U_i,U_j)\ge\lambda,
 \qquad 0<\eta\le\frac{\lambda^3}{r^2},\quad 0<\lambda<1.
\]
Let $Q$ be a uniformly random copy of $K_r$ with its $i$th vertex
in $U_i$. Then, for every $v\in V(G)$,
\[
 \Pr(v\text{ is adjacent to every vertex of }Q)
 \ge\prod_{i=1}^r d_G(v,U_i)-4\lambda.
\]
\end{lemma}

We shall use the following immediate averaging consequence of the lemma above.
\begin{samepage}
\begin{corollary}\label{lem:extension}
Let $U_1,\ldots,U_r$ be possibly repeated sets in an $N$-vertex graph
$G$. Suppose their pairs are $\eta$-regular and
$\prod_{i<j}d_G(U_i,U_j)\ge\lambda$, where $0<\lambda<1$ and
$0<\eta\le\lambda^3/r^2$. Then some $K_r$ with its $i$th vertex in
$U_i$ has at least
\[
 \sum_{v\in V(G)}\prod_{i=1}^r d_G(v,U_i)-4\lambda N
\]
common neighbours.
\end{corollary}
\end{samepage}
\begin{proof}
Let $Q$ be the uniformly random clique from
Lemma~\ref{lem:extension-prob}, and let $N(Q)$ denote its
common-neighbour set. By linearity of expectation,
\[
 \begin{aligned}
 \mathbb E\,|N(Q)|
 =\sum_{v\in V(G)}\Pr(v\in N(Q))\ge\sum_{v\in V(G)}\prod_{i=1}^r d_G(v,U_i)-4\lambda N.
 \end{aligned}
\]
Thus some $Q$ has at least this many common neighbours.
\end{proof}

\subsection{Parameters and auxiliary graphs}\label{partite upper}
We now consider the random upper bound for $\alpha\ge\alpha_r=(r^{1/r}-1)^r$. 
Put
\[
 p=(1+\alpha^{1/r})^{-1},\qquad q=1-p,
 \qquad \alpha=(q/p)^r.
\]
Since $\alpha_r\le\alpha\le1$, we have $\frac12\le p\le r^{-1/r}$ and $1-r^{-1/r}\le q\le\frac12.$ Thus $p,q\in I_r$ and $p^r,q^r\le1/r$.

Fix $\zeta>0$ and let $N=\lceil(p^{-r}+\zeta)n\rceil$.
Suppose, for a contradiction, that $K_N$ admits a red--blue colouring containing neither a red $B_{\lceil\alpha n\rceil}^{(r)}$ nor a blue $B_n^{(r)}$. Let $R$ and $B$ denote the subgraphs consisting of all red edges and all blue edges, respectively. Let $\bk_R$ and $\bk_B$ denote the maximum numbers of pages over red and blue $K_r$ spines, respectively.

Set
\[
\kappa=\frac{\zeta p^r q^r}{2(1+\zeta p^r)}>0.
\]
Since $\bk_R<\alpha n$, $\bk_B<n$, $\alpha p^r=q^r$
and $q\le p$, we obtain
\begin{equation}
\begin{aligned}
\frac{\bk_R}{N}
&\le\frac{q^r}{1+\zeta p^r}
=q^r-2\kappa,\\
\frac{\bk_B}{N}
&\le\frac{p^r}{1+\zeta p^r}
\le p^r-2\kappa.
\end{aligned}
\label{eq:forbidden}
\end{equation}

Choose $\gamma\in(0,1)$ first, sufficiently small that
$r\gamma<\kappa/10$. Next choose $\lambda>0$ so that
\[
\lambda<\min\{\kappa/40,\gamma^{\binom r2},3^{-\binom r2}\}.
\]
Then choose $\varepsilon>0$ with
\[
 \varepsilon<\min\{\kappa/10,\lambda^3/r^2\},
\]
and finally choose $M_0$ so large that $M_0^{-1}<\kappa/10$.
These choices ensure both density-product conditions in
Corollary~\ref{lem:extension} and its regularity condition. They also give
\[
 M_0^{-1}+\varepsilon+r\gamma+4\lambda<2\kappa/5<\kappa/2.
\]
All parameters are fixed before $n$. Since the regularity lemma gives
$k\le M(\varepsilon/2,M_0)$, the number of clusters is bounded
independently of $n$; hence every $O_r(k)/N$ and $O(k)/N$ term below
is $o(1)$.
Apply Lemma~\ref{lem:regularity} to the red graph with parameter
$\varepsilon/2$ to obtain $k$ equitable clusters
$V_1,\ldots,V_k$ of size $N/k+O(1)$.
Pairs that are regular in red are regular in blue with parameter
$\varepsilon$ for all large $n$. For self-pairs, this uses
\[
 d_B(X,Y)=1-d_R(X,Y)-\frac{|X\cap Y|}{|X||Y|};
\]
the last term is $O(1/(\varepsilon |V_i|))$ for the tested subsets
of a cluster. Thus each cluster is internally regular in both colours,
and each index has at most $\varepsilon k$ irregular partners.
For $i,j\in[k]$, put $d_{ij}:=d_R(V_i,V_j)$.

Call a cluster red-majority or blue-majority according to the colour
of at least half its internal edges, breaking ties arbitrarily.
Its majority-colour density is at least $1/3$ for large $n$.
Let $\RR,\BB$ be the two index classes. Define the graph $H_R$ on $\RR$
by joining $i,j$ when their cross-pair is regular and has blue
density at least $\gamma$. Define $H_B$ on $\BB$ analogously,
using red cross-density.

\begin{lemma}\label{lem:clique-free}
Both $H_R$ and $H_B$ are $K_{r+1}$-free.
\end{lemma}
\begin{proof}
Suppose the clusters $V_1,\ldots,V_{r+1}$ correspond to a clique of
$H_R$. For each $1\le i\le r+1$, Corollary~\ref{lem:extension} applies in red to $r$ copies of $V_i$, since the pair-density product is at least $3^{-\binom{r}{2}}>\lambda$, so we obtain
\[
\begin{aligned}
\bk_R&\ge\sum_{v\in V(K_N)} d_R(v,V_i)^r-4\lambda N.
\end{aligned}
\]
For each $1\le j\le r+1$, Corollary~\ref{lem:extension} applies in blue to the $r$ distinct clusters $V_i$ with $i\ne j$, whose pair-density product is at least $\gamma^{\binom{r}{2}}>\lambda$, so we obtain
\[
\begin{aligned}
\bk_B&\ge\sum_{v\in V(K_N)}\prod_{i\ne j}d_B(v,V_i)-4\lambda N.
\end{aligned}
\]
Since $d_B(v,V_i)=1-d_R(v,V_i)-\frac{\boldsymbol1_{v\in V_i}}{|V_i|}$,
the telescoping product inequality ($\left|\prod_{i=1}^m x_i-\prod_{i=1}^m y_i\right| \leq \sum_{i=1}^m |x_i-y_i|, x_i,y_i\in[0,1]$) and
$\sum_{v\in V(K_N)}\boldsymbol1_{v\in V_i}/|V_i|=1$ give, for each $j$,
\begin{align*}
0\le\sum_{v\in V(K_N)}\left[\prod_{i\ne j}(1-d_R(v,V_i))
             -\prod_{i\ne j}d_B(v,V_i)\right] 
\le\sum_{v\in V(K_N)}\sum_{i\ne j}\frac{\mathbf{1}_{v\in V_i}}{|V_i|}
=\sum_{i\ne j}\sum_{v\in V(K_N)}\frac{\mathbf{1}_{v\in V_i}}{|V_i|}= r.
\end{align*}
Therefore, replacing a product of these blue densities by $\prod_{i\ne j}(1-d_R(v,V_i))$ loses at most $r$ in total for each $j$.

Set $t=(q/p)^{r-1}$. Theorem~\ref{thm:scalar} at $s=p$ gives that for each \(v\in V(K_N)\),
\[
\Psi_{r,p}\bigl(d_R(v,V_1),\ldots,d_R(v,V_{r+1})\bigr)
\ge(r+1)q^{r-1}.
\]
By the definition of $\Psi_{r,p}$, summing the $r+1$ red estimates
and $t$ times the $r+1$ blue estimates and then averaging over the $r+1$ cases therefore yields
\begin{align*}
\bk_R+t\bk_B&\ge\frac{1}{r+1}\sum_{v\in V(K_N)} \left(\sum_{i=1}^{r+1} d_R(v,V_i)^r+t\sum_{j=1}^{r+1} \prod_{i\ne j}(1-d_R(v,V_i))\right)-4\lambda N(1+t)-tr\\
&\ge\frac{N}{r+1}\cdot(r+1)q^{r-1} -4\lambda N(1+t)-tr\\
&=\bigl[q^{r-1}-4\lambda(1+t)\bigr]N-tr.
\end{align*}
On the other hand, \eqref{eq:forbidden} and
$q^r+tp^r=q^{r-1}(p+q)=q^{r-1}$ give
\[
\bk_R+t\bk_B\le\bigl[q^{r-1}-2\kappa(1+t)\bigr]N.
\]
Comparing these bounds gives
$ (2\kappa-4\lambda)(1+t)N\le tr$,
a contradiction for large $n$ since $4\lambda<\kappa/10$ and $t$
is fixed. Interchanging the colours and applying
Theorem~\ref{thm:scalar} at $s=q$ with
$t'=(p/q)^{r-1}$, using $p^r+t'q^r=p^{r-1}$,
gives the same contradiction for $H_B$.
\end{proof}

\subsection{Tur\'an--Jensen averaging}
Put $a=|\RR|/k$. If both classes are nonempty, set
\[
 \bar d=\frac1{|\RR||\BB|}
       \sum_{i\in\RR,j\in\BB}d_{ij}.
\]
\begin{lemma}\label{lem:turan-jensen}
If both classes are nonempty, then
\begin{align}
 \bk_R/N&\ge a/r+(1-a)\bar d^r-\xi,\label{eq:red-tj}\\
 \bk_B/N&\ge(1-a)/r+a(1-\bar d)^r-\xi,\label{eq:blue-tj}
\end{align}
where one may take
$\xi=k^{-1}+\varepsilon+r\gamma+4\lambda+o(1)$.
If one class is empty, the other colour has at least
$(1/r-\xi)N$ pages on a monochromatic $K_r$.
\end{lemma}
\begin{proof}
Fix $i\in\RR$. Since $V_i$ is internally regular and has red density
at least $1/3$, Corollary~\ref{lem:extension} applies to $r$ copies of
$V_i$ in red, yielding
\[
 \bk_R\ge\sum_{v\in V(K_N)}d_R(v,V_i)^r-4\lambda N.
\]
Partitioning the sum according to the cluster containing $v$,
Jensen's inequality gives, for each $j$,
\[
 \sum_{v\in V_j}d_R(v,V_i)^r
 \ge |V_j|\left(\frac1{|V_j|}
       \sum_{v\in V_j}d_R(v,V_i)\right)^r
 =|V_j|d_{ij}^r.
\]
Since the partition is equitable, we have $|V_j|=N/k+O(1)$
uniformly in $j$. Combining the preceding estimate with equitability,
we obtain
\[
\begin{aligned}
\bk_R
\ge \sum_{j=1}^k |V_j|d_{ij}^r-4\lambda N
\ge \frac{N}{k}\sum_{j=1}^k d_{ij}^r
    -4\lambda N-O(k).
\end{aligned}
\]
Consequently, dividing both sides by $N$, we obtain
\[
\frac{\bk_R}{N}
\geq \frac{1}{k}\sum_{j=1}^k d_{ij}^r
-4\lambda-O(k/N)
=\frac{1}{k}\sum_{j=1}^k d_{ij}^r
-4\lambda-o(1).
\]
Averaging over $i\in\mathcal R$ therefore gives
\begin{align*}
\frac{\bk_R}{N}&\geq\frac{1}{k|\mathcal R|}\sum_{i\in\mathcal R}\sum_{j=1}^kd_{ij}^r-4\lambda-o(1)\\
&=\frac{1}{k|\mathcal R|}\sum_{i\in\mathcal R}\sum_{j\in\mathcal R} d_{ij}^r+\frac{1}{k|\mathcal R|}\sum_{i\in\mathcal R}\sum_{j\in\mathcal B} d_{ij}^r-4\lambda-o(1).
\end{align*}

First consider the contribution from pairs within $\mathcal{R}$.
Since $H_R$ is $K_{r+1}$-free by Lemma~\ref{lem:clique-free}, Tur\'an's theorem guarantees at least $|\mathcal R|^2/(2r)-|\mathcal R|/2$ nonedges in $H_R$. Excluding at most $\varepsilon k|\mathcal R|/2$ irregular pairs, each remaining nonedge $\{i,j\}$ satisfies $d_{ij}>1-\gamma$ by the definition of $H_R$. Counting each such pair twice in the sum, we obtain

\begin{align*}
\frac{1}{k|\mathcal R|}\sum_{i\in\mathcal R}\sum_{j\in\mathcal R}d_{ij}^r
&\ge
\frac{2}{k|\mathcal R|}
\left(
\frac{|\mathcal R|^2}{2r}
-\frac{|\mathcal R|}{2}
-\frac{\varepsilon k|\mathcal R|}{2}
\right)(1-\gamma)^r \\&=
\left(\frac{a}{r}-\frac{1}{k}-\varepsilon\right)(1-\gamma)^r
\ge \frac{a}{r}-\frac{1}{k}-\varepsilon-r\gamma.
\end{align*}
For the last inequality, put $C=a/r-k^{-1}-\varepsilon\le1$.
If $C\ge0$, use $(1-\gamma)^r\ge1-r\gamma$; if $C<0$,
then $C(1-\gamma)^r\ge C>C-r\gamma$.

Next we estimate the cross contribution over $i\in\mathcal{R},j\in\mathcal{B}$. For these pairs, we retain all of them. By Jensen's inequality and the definition of $\bar d$,
\[
 \frac1{k|\RR|}\sum_{i\in\mathcal R}\sum_{j\in\mathcal B}d_{ij}^r
 =\frac{|\BB|}{k}\cdot
   \frac1{|\RR||\BB|}\sum_{i\in\mathcal R}\sum_{j\in\mathcal B}d_{ij}^r
 \ge\frac{|\BB|}{k}\left(
   \frac1{|\RR||\BB|}\sum_{i\in\mathcal R}\sum_{j\in\mathcal B}
        d_{ij}\right)^r
 =(1-a)\bar d^r.
\]
Adding the estimates for $i,j\in\RR$ and $i\in\RR$, $j\in\BB$,
together with the extension error $4\lambda+o(1)$, proves
\eqref{eq:red-tj}.

To prove \eqref{eq:blue-tj}, interchange the colours and average
over $i\in\BB$. Similarly, we obtain that 
\begin{align*}
\frac{\bk_B}{N}&\geq\frac{1}{k|\mathcal B|}\sum_{i\in\mathcal B}\sum_{j=1}^k(1-d_{ij})^r-4\lambda-o(1)\\
&=\frac{1}{k|\mathcal B|}\sum_{i\in\mathcal B}\sum_{j\in\mathcal B} (1-d_{ij})^r+\frac{1}{k|\mathcal B|}\sum_{i\in\mathcal B}\sum_{j\in\mathcal R} (1-d_{ij})^r-4\lambda-o(1).
\end{align*}
The same Tur\'an argument for $i,j\in\BB$ gives a
contribution of at least
$(1-a)/r-k^{-1}-\varepsilon-r\gamma$. For
$i\in\BB$ and $j\in\RR$, the average blue density is $1-\bar d$,
so Jensen's inequality gives a contribution of at least
$a(1-\bar d)^r$. Including the extension error $4\lambda+o(1)$ proves
\eqref{eq:blue-tj}.

The error $\xi$ is independent of the relative sizes of
$\RR$ and $\BB$; in particular, it contains no factor $1/a$ or
$1/(1-a)$. If $\RR=\varnothing$, all $k$ clusters are
blue-majority. Applying the same Tur\'an argument to all of them
gives a contribution of at least
$1/r-k^{-1}-\varepsilon-r\gamma$. Including the extension error
then yields $\bk_B/N\ge1/r-\xi$. The case $\BB=\varnothing$ is
symmetric.
\end{proof}

\begin{proof}[Proof of Theorem~\ref{thm:main}]
The lower bounds were discussed in the Introduction. 
It therefore remains to establish the matching upper bound. 
We first treat the case $\alpha\ge\alpha_r$.
Choose the parameters in the
upper-bound argument so that
$M_0^{-1}+\varepsilon+r\gamma+4\lambda<\kappa/2$, and then
take $n$ large enough that the residual $o(1)$ is below $\kappa/2$. Thus $\xi<\kappa$.
If both classes occur and $\bar d\ge q$, then
\eqref{eq:red-tj} gives
\[
 \bk_R/N\ge a/r+(1-a)q^r-\xi\ge q^r-\xi,
\]
where the last inequality follows from $q^r\le1/r$, so that
$a/r\ge a q^r$. This contradicts \eqref{eq:forbidden} because
$\xi<2\kappa$. If $\bar d<q$, then $1-\bar d>p$ and
\eqref{eq:blue-tj} gives
\[
 \bk_B/N\ge(1-a)/r+a p^r-\xi\ge p^r-\xi,
\]
using $p^r\le1/r$; this also contradicts \eqref{eq:forbidden}. If $\BB=\varnothing$, Lemma~\ref{lem:turan-jensen} gives
$\bk_R/N\ge1/r-\xi$; if $\RR=\varnothing$, it gives
$\bk_B/N\ge1/r-\xi$. Since $p^r,q^r\le1/r$ and
$\xi<2\kappa$, either case contradicts \eqref{eq:forbidden}. Since $\zeta>0$ was arbitrary, this proves
the required upper bound for $\alpha\ge\alpha_r$.

Since the upper bound has been established at
$\alpha=\alpha_r$, we have
\[
R(B_{\lceil\alpha_r n\rceil}^{(r)},B_n^{(r)})
\le ((1+\alpha_r^{1/r})^r+o(1))n.
\]
Thus, for every fixed $0<\alpha<\alpha_r$, monotonicity of the Ramsey number gives
\[
R(B_{\lceil\alpha n\rceil}^{(r)},B_n^{(r)})
\le R(B_{\lceil\alpha_r n\rceil}^{(r)},B_n^{(r)})
\le ((1+\alpha_r^{1/r})^r+o(1))n
=(r+o(1))n,
\]
where the equality follows by substituting $\alpha_r=(r^{1/r}-1)^r$.
\end{proof}

\section{Further questions}
The scalar inequality is now proved by one argument for every
$r\ge3$: interior minima are forced to be symmetric by the Hessian
criterion, and the root inequality excludes the only possible
boundary configuration. The ordinary book case $r=2$ behaves
differently; the lower bounds of~\cite{FLY} show that additional
behaviour really occurs.

Other natural questions concern exact goodness thresholds below
$\alpha_r$, structural stability away from or at the crossing, and
error terms obtained without a full regularity lemma. The uniqueness
of equality in Theorem~\ref{thm:scalar} may be useful for such
questions, but scalar equality alone does not classify all extremal
Ramsey colourings.

\section*{Declaration on the use of AI}
An initial draft of the proof of Theorem~\ref{thm:scalar} was produced with the assistance of ChatGPT-6.0. For $r\ge4$, this first version relied on a lengthy exceptional-coordinate analysis, multiplicative Jensen reductions, and extensive Python-based exact computations. We then substantially simplified and restructured the proof into its current uniform analytic form, isolating Lemma~\ref{lem:hessian-symmetry} and Lemma~\ref{lem:root} as standalone key results. ChatGPT was  also used for checking proofs, language editing, and manuscript polishing. The authors verified all final proofs and take full responsibility for the manuscript.

\end{document}